\documentclass[11pt,a4paper]{amsart}
\usepackage[margin=28mm]{geometry}
\usepackage{amsmath,amssymb,amsthm}
\usepackage[hidelinks,
  pdftitle={Rank rigidity at infinity},
  pdfauthor={Nicola Cavallucci, Alexander Lytchak, Stephan Stadler}]{hyperref}
\newcommand{\R}{\mathbb R}
\newcommand{\Ga}{\Gamma}
\newcommand{\bd}{\partial_\infty X}
\newcommand{\Tits}{\partial_T X}
\newcommand{\eps}{\varepsilon}
\DeclareMathOperator{\diam}{diam}
\DeclareMathOperator{\Ant}{Ant}
\DeclareMathOperator{\pr}{pr}
\DeclareMathOperator{\spanlin}{span}
\newtheorem{theorem}{Theorem}
\newtheorem{proposition}[theorem]{Proposition}
\newtheorem{lemma}[theorem]{Lemma}
\newtheorem{corollary}[theorem]{Corollary}
\numberwithin{equation}{section}
\title{Rank rigidity at infinity}
\author[N. Cavallucci]{Nicola Cavallucci}
\author[A. Lytchak]{Alexander Lytchak}
\author[S. Stadler]{Stephan Stadler}
\date{}
\begin{document}
\begin{abstract}
We adapt the argument of \cite{CLS} to geometric actions on proper
$\mathrm{CAT}(0)$ spaces without assuming geodesic completeness.
We propose a proof that, in the absence of a periodic rank-one line,
the Tits boundary is a nontrivial spherical join or a thick
irreducible spherical building of rank at least two.
\end{abstract}
\maketitle

\section{Statements and scope}
Throughout, an infinite discrete group $\Ga$ acts properly discontinuously,
cocompactly and isometrically on a proper $\mathrm{CAT}(0)$ space $X$.
Set $n=1+\dim\Tits$, the maximal flat dimension. A rank-one line
is a line which does not bound a flat half-plane. We take as given
the results of \cite{CLS} specified below.

\begin{theorem}[Boundary alternative]\label{thm:boundary}
If there is no $\Ga$-periodic rank-one line, then $\Tits$ is a
nontrivial spherical join or a thick irreducible spherical building
of rank $n\ge 2$. In particular the existence of a rank-one line
implies the existence of a periodic one.
\end{theorem}

In rank at least three we obtain the following consequence.

\begin{corollary}[A model for the group]\label{cor:model}
Suppose that $n\ge 3$ and that $\Ga$ has no rank-one axis in $X$.
In the join case, a minimal nonempty closed convex $\Ga$-invariant
subset of $X$ splits as a product of two unbounded spaces. In the
irreducible building case, $\Ga$ acts geometrically on an irreducible
symmetric space of noncompact type or a proper Euclidean building
of rank $n$.
\end{corollary}

The conclusion of Corollary~\ref{cor:model} appears to hold in rank
two as well, but we do not treat this case here, since the proof is
very involved and requires very different tools.

\subsection{Structure of the proofs}
Section~\ref{sec:prelim} contains the preliminary reductions.
In Section~\ref{sec:pair} we adapt the proof of Theorem~C of
\cite{CLS} to obtain a pair of antipodal minimal points.
Section~\ref{sec:coarseminimal} treats minimal actions on the visual
boundary. Section~\ref{sec:sym} treats the case of a nonempty proper
closed symmetric subset at infinity. We combine these arguments
in Section~\ref{sec:conclusion} to prove Theorem~\ref{thm:boundary}.
Section~\ref{sec:model} gives the proof of Corollary~\ref{cor:model}.

\section*{Acknowledgements}
We thank Bruce Kleiner for asking whether our rank rigidity theorem
\cite{CLS} extends to spaces that are not geodesically complete.

\section*{AI statement}
We used ChatGPT (GPT-6.3) to quickly adapt the arguments from our earlier paper
\cite{CLS} to the setting without geodesic completeness.

\section{Preliminaries}\label{sec:prelim}

\subsection{Notation}\label{sec:notation}
Write $Z=\Tits$ and $|p,q|=\min\{\pi,d_T(p,q)\}$ for the angular
distance. Closed sets at infinity refer to the cone topology unless
specified otherwise. A minimal set is a minimal nonempty closed
$\Ga$-invariant subset of $\bd$. Its points are called minimal.
A full sphere is a round $(n-1)$-sphere in $Z$ for the angular metric.
For any full sphere $\sigma$, the antipode extension lemma
\cite[Lemma~2.10]{CM} gives
\begin{equation}\label{eq:anti}
 |z,p|=\pi-d(p,\Ant(z)\cap\sigma)\quad(p\in\sigma),
 \qquad \Ant(z)=\{q:|z,q|=\pi\}.
\end{equation}
The union of full spheres is cone dense. In fact for a fixed full
sphere $\sigma$ and any $\gamma_i o\to z$ with
$\gamma_i^{-1}o\to z'$, take an antipode of $z'$ in $\sigma$ and
use $\pi$-convergence \cite[Lemma~2.3]{CLS}. We use the limit
semigroup and the pulling lemma of
\cite[Sections~2.6--2.7, Lemma~2.5]{CLS}. These constructions
require only properness and cocompactness.

By Geoghegan--Ontaneda \cite[Corollary~3]{GO} there is $D<\infty$
such that for all $x,y\in X$ some ray from $x$ meets $\overline B_D(y)$.
As in \cite[proof of Lemma~2.16]{CM}, for every $p\in\bd$ and $y\in X$
there is a line ending at $p$ that meets $\overline B_D(y)$.

\subsection{Reduction}\label{sec:reduction}
In the proof of Theorem~\ref{thm:boundary} we may assume that $X$ is
$\Ga$-minimal, irreducible and non-Euclidean, and that $Z$ is connected,
does not split as a nontrivial spherical join and satisfies
\[
 \diam_T Z\le \frac{3\pi}{2}.
\]

Indeed, suppose that $\Ga$ has no rank-one axis. The diameter bound
follows from Papasoglu and Swenson \cite[Theorem~23]{PS}. Since $d_T$ is
the length metric induced by the angular distance, $Z$ is path
connected, hence so is $\bd$. As $X$ contains a line, $Z$ has at
least two points and therefore $n\ge2$. If $Z$ splits as a nontrivial
spherical join, the first alternative of the theorem holds.

Every point of $Z$ has an antipode by \cite[Lemma~2.16]{CM}.
Thus the circumradius of $Z$ is at least $\pi$. By
\cite[Corollary~3.10]{CMstruct} there is a canonical closed convex
boundary-minimal subset $X_0\subset X$ with $\partial_T X_0=Z$.
Thus no proper closed convex subset of $X_0$ has full boundary.
The action of $\Ga$ on $X_0$ is geometric. It is minimal since
every nonempty closed convex $\Ga$-invariant subset of $X_0$ is
coarsely dense and hence has full boundary.

Thus, we may replace $X$ by $X_0$ and assume that the action is minimal.
Boundary-minimality rules out any
nontrivial bounded factor, and a product of two unbounded factors would give
a nontrivial spherical join at infinity. Hence $X$ is irreducible.
Since $n\ge2$, it has no Euclidean factor. In particular $\Ga$
fixes no point at infinity by \cite[Theorem~M]{CMfix}.

\section{Antipodal minimal points}\label{sec:pair}

We explain how to adapt \cite[Sections~2--8]{CLS} under the
assumptions of Section~\ref{sec:reduction}.
In the incompressibility criterion of \cite[Lemma~2.6]{CLS} we allow
the basepoint in condition~(iii) to move a uniformly bounded distance.
\begin{lemma}\label{lem:inc}
For $p,q\in Z$ put $\theta=|p,q|$. The following are equivalent.
\begin{enumerate}
\item Every limit operator preserves the distance between $p$ and $q$.
\item $|\hat p,q|=\pi-\theta$ for every $\hat p\in\Ant(p)$.
\item For every $x\in X$ there exists $y\in\overline B_D(x)$
with $\angle_y(p,q)=\theta$.
\end{enumerate}
\end{lemma}
\begin{proof}
Pulling from $\hat p$ as in \cite[Lemma~2.5]{CLS} gives an operator
$T$ with $|Tp,Tq|=\pi-|\hat p,q|$, giving the first implication.
For the second, take $y$ on a line ending at $p$ as above. Its other
endpoint $\hat p$ satisfies
\[
 \pi\le\angle_y(p,q)+\angle_y(q,\hat p)
 \le |p,q|+|q,\hat p|=\pi .
\]
For the last implication, comparison angles at $y$ equal $\theta$,
so at every $x$ and $t>0$
\[
 d((xp)(t),(xq)(t))\ge 2t\sin(\theta/2)-2D.
\]
Use $x=\gamma_i^{-1}o$, translate by $\gamma_i$ and pass to a limit
realizing $Tp,Tq$ on this pair. Let $t$ tend to infinity. The reverse
inequality is the nonexpansion of limit operators.
\end{proof}

\subsection{Finite traces and local incompressibility}
Assume, as in \cite[Section~5]{CLS}, that no two minimal points are
antipodal. Choose a minimal $n$-flat with ideal sphere $\Sigma$.
The construction of the retractions onto $\Sigma$ and onto the
incompressible set $K\subset\Sigma$ in \cite[Lemmas~3.1 and~3.3]{CLS}
uses only properness and cocompactness. Every point of $K$ is minimal,
so $K$ contains no antipodal pair. As shown after \cite[Lemma~3.3]{CLS},
$K$ lies in an open hemisphere and the group $J$ has a fixed point in $K$.

By Section~\ref{sec:reduction}, $\Ga$ acts minimally on $X$ without
a fixed point at infinity. Since $X$ is irreducible,
\cite[Theorem~8]{Ricks} gives the invariant radius estimate
\cite[(5.1)]{CLS}.

The simultaneous collapse of \cite[Lemma~3.4]{CLS} and the spherical
rigidity theorem \cite[Theorem~4.2]{CLS} apply unchanged. The diameter
argument of \cite[Section~5]{CLS} therefore gives a minimal set $M$
with finite nonempty trace $M\cap\Sigma$, as in \cite[Proposition~5.1]{CLS}.

The proof of \cite[Proposition~6.1]{CLS} through
\cite[(6.1)]{CLS} uses marked flats, limits of segments and
boundary-minimal cores of parallel sets and requires no extension of
rays. Thus $M$ is uniformly separated in the Tits angle and there
exists $\beta>0$ such that
\[
 B_\beta(a)\subset\partial_T P(c)
 \qquad\text{for every line }c\text{ with }c(+\infty)=a\in M.
\]
To finish the proof, fix $a\in M$, $\xi\in B_\beta(a)$ and $x\in X$.
Choose a line $c$ ending at $a$ and $y\in c\cap\overline B_D(x)$.
The product splitting of $P(c)$ gives $\angle_y(a,\xi)=|a,\xi|$.
Lemma~\ref{lem:inc} now gives incompressibility of the pair $a,\xi$.
This is all that is needed in the successive circumcenter construction
and the proof that $K$ is a full-dimensional spherical polytope
in \cite[Lemmas~7.1 and~7.2]{CLS}.

\begin{lemma}\label{lem:spherical}
Let $U$ be an incompressible spherical convex set of full dimension
contained in an open hemisphere of its model sphere, and let
$p\in U^\circ$. Every full sphere through $p$ contains $U$.
\end{lemma}
\begin{proof}
Let $\sigma$ contain $p$. For $q\in U\setminus\{p\}$ choose $u\in U$
a little beyond $p$ on the continuation of $qp$ in the model, with
$|u,q|<\pi$. Take $b\in\Ant(u)\cap\sigma$.
Lemma~\ref{lem:inc} gives
\[
 |b,p|=\pi-|u,p|=|b,q|+|q,p|<\pi .
\]
Consequently $q\in[b,p]\subset\sigma$.
\end{proof}

\subsection{The reflection step}
For chambers $hK$ we use Lemma~\ref{lem:spherical} in place of
\cite[Lemma~7.3]{CLS}. In the proof of \cite[Lemma~8.1]{CLS} the
pair $hx,\eta$ is compressible, with $hx$ interior to $hK$.
Lemma~\ref{lem:inc} gives $b\in\Ant(hx)$ with
\[
 |hx,\eta|+|\eta,b|>\pi .
\]
For $z\in h\Sigma$ sufficiently close to $hx$ we have $z\in hK$,
so $|b,z|=\pi-|hx,z|$ by Lemma~\ref{lem:inc}(2).
Thus \cite[Lemma~2.1]{CLS} gives a full sphere through $hx$ and $b$.
By Lemma~\ref{lem:spherical} it contains $hK$, and by the above
inequality it cannot contain $\eta$. This gives the
sphere $\sigma_1$ required in that argument. The construction of
$\sigma_2$ uses local incompressibility, part~(2) of
Lemma~\ref{lem:inc} and \cite[Lemma~2.1]{CLS}. The remaining frame
and reflection arguments of \cite[Sections~8.1--8.2]{CLS} take place
at infinity. The reflected chambers cover $\Sigma$, contradicting
the absence of antipodal minimal points.

\section{Minimal boundary dynamics}
\label{sec:coarseminimal}

\begin{proposition}\label{prop:coarseminimal}
Let an infinite discrete group $\Ga$ act geometrically on a proper
$\mathrm{CAT}(0)$ space $X$. If the action on $\bd$ is minimal,
then $X$ contains a line of rank one.
\end{proposition}

We replace the use of \cite{OR} in \cite[Sections~9.2--9.3]{CLS}.
Suppose to the contrary that every line bounds a flat half-plane.
A line exists by properness and cocompactness. Translating larger
and larger discs in a half-plane into a bounded region shows that
the maximal flat dimension $n$ is at least two. We use the constant $D$ from
Section~\ref{sec:notation}.

\subsection{Approximation by rays}
Write $r_{x,\xi}$ for the unit speed ray from $x$ to $\xi$.
For $x,y\in X$ define
\[
 d_\xi(x,y)=\lim_{t\to\infty}
 d\big(r_{x,\xi}(t),r_{y,\xi}(t)\big).
\]
This is a pseudometric bounded by $d$. It is upper semicontinuous
as a function of $\xi$, being the infimum of continuous functions.
Taking a countable dense set of pairs and using the Lipschitz bound
in each variable gives a dense $G_\delta$ set of simultaneous
continuity points for all pairs.

\begin{lemma}\label{lem:coarsetransitive}
There is a $\Ga$-invariant dense $G_\delta$ set $G\subset\bd$ of
such continuity points with the following additional property.
For $\xi\in G$, $x\in X$ and any parametrized line $d_0$ there
exist $t_i\to\infty$ and $\gamma_i\in\Ga$ such that
$\gamma_i r_{x,\xi}(t_i+\cdot)$ converges locally uniformly to a
line $d_1$ with $d(d_1(s),d_0(s))\le D$ for all $s\in\R$.
\end{lemma}

\begin{proof}
For fixed $x,d_0$ and $k\in\mathbb N$, $k\ge 1$, require that for
some $t>2k$ and $\gamma\in\Ga$,
\[
 \max_{|s|\le k}
 d\big(\gamma r_{x,\xi}(t+s),d_0(s)\big)<D+1/k.
\]
This is an open condition. To see density, fix $\zeta\in\bd$.
Every pair of boundary points is dual, since the set of points
dual to any given point is nonempty by cocompactness, closed
and invariant. Thus there are $g_j\in\Ga$ with
$g_jd_0(0)\to\zeta$ and $g_j^{-1}x\to d_0(-\infty)$.
The segments from $d_0(k)$ to $g_j^{-1}x$ converge on compact
intervals to $s\mapsto d_0(k-s)$ for $s\ge0$.
Choose a ray $r_{x,\xi_j}$ meeting the closed $D$-ball about
$g_jd_0(k)$ at time $T_j$. Then $\xi_j\to\zeta$ and
$T_j\to\infty$. Put $l_j=d(x,g_jd_0(k))$. At time $T_j-k+s$
the ray is within $D$ of the point at distance $(k-s)l_j/T_j$
from $g_jd_0(k)$ on the segment back to $x$, by convexity.
Since $l_j/T_j\to1$, the desired inequality follows for
$\gamma=g_j^{-1}$ and $t=T_j-k$ when $j$ is large.

Intersect these open dense sets over $k$ and countable dense
subsets of $X$ and of the space of parametrized lines. The latter
space is separable by properness and compactness of the sets of
lines based in compact sets. Approximation on successively larger
intervals gives the assertion for arbitrary $x,d_0$, since
asymptotic rays stay within their initial distance. A subsequence
converges by properness. Intersect also with the simultaneous
continuity set and then intersect all $\Ga$-translates of the
resulting set.
\end{proof}

\subsection{Generic parallel sets}
Let $Y_\xi$ be the completion of the metric quotient of
$(X,d_\xi)$, and denote the quotient map into it by $q_\xi$.
For every line $c$ with $c(+\infty)=\xi$, the restriction of
$q_\xi$ to $P(c)$ is an isometric embedding, by translation in
the line factor.

\begin{lemma}\label{lem:coarseflat}
There are an integer $2\le r\le n$ and a compact metric space $K_0$
such that, for every $\xi\in G$ and every line $c$ ending at $\xi$,
\[
 q_\xi(P(c))=Y_\xi,\qquad P(c)\cong \R^r\times K_0 .
\]
The splitting can be chosen with $c$ in the first coordinate direction.
\end{lemma}

\begin{proof}
Given $x$ and $d_0$, choose $t_i,\gamma_i$ as in
Lemma~\ref{lem:coarsetransitive}. A locally uniform subsequential
limit of
\[
 (y,s)\longmapsto\gamma_i r_{y,\xi}(t_i+s)
\]
exists by properness and equicontinuity on compact subsets.
For each $y$ the limiting line is parallel to $d_0$.
Evaluation at $s=0$ therefore induces an isometric embedding
$Y_\xi\to P(d_0)$ sending $q_\xi(x)$ within $D$ of $d_0(0)$.
Here we use completeness of $P(d_0)$ to extend over the completion.

Taking $d_0$ parallel to $c$ and precomposing with $q_\xi|_{P(c)}$
gives isometric self-embeddings of $P(c)$ sending any point within
$D$ of any other point. Thus every isometric self-embedding of
$P(c)$ is onto by \cite[Lemma~6.6]{CLS}. In particular
$q_\xi(P(c))=Y_\xi$, and
$P(c)$ is cocompact. The same construction for two generic endpoints
gives isometric embeddings of their parallel sets in both directions.
By surjectivity of the compositions these sets are isometric.

Write $P(c)=\R\times C$. Fix $\theta\in\partial_\infty C$.
For $0<\alpha<\pi/2$, let $\xi_\alpha$ be the endpoint of the
product ray with speeds $\cos\alpha$ towards $\xi$ and $\sin\alpha$
towards $\theta$. For $u,v\in C$ one has
\[
 d_{\xi_\alpha}((0,u),(0,v))
 =\lim_{t\to\infty}d_C(r_{u,\theta}(t),r_{v,\theta}(t)).
\]
The right side is independent of $\alpha$. Since $\xi_\alpha\to\xi$,
continuity at $\xi$ shows that it equals $d_C(u,v)$. Hence the
distance between the two rays is constant. For every $t>0$, shifting
all points of $C$ by time $t$ towards $\theta$ gives an isometric
embedding. Its product with the identity of $\R$ is onto, so this
shift is surjective. Thus every point lies on a line towards
$\theta$, and all these lines are parallel, since the shifts and
their inverses preserve distances. The parallel set splitting
splits a line off $C$. Repeating in the remaining factors gives
$\R^r\times K_0$, since an unbounded proper factor contains a ray
and the flat dimension is finite. We have $r\ge2$ by the half-plane
assumption. The compact factor is determined up to isometry by the
metric space, since the maximal Euclidean flats are exactly the
slices over points of the compact factor.
\end{proof}

\subsection{A compact family of maps}
Put $b=\diam K_0$ and fix $o\in X$.
For $\xi\in G$, compose $q_\xi$ with the isometric identification
in Lemma~\ref{lem:coarseflat} and projection onto $\R^r$, choosing
coordinates so that $\xi$ points along $e_1$ and the map $Q$ sends
$o$ to $0$. Then
\begin{equation}\label{eq:coarsequotient}
 d_\xi(x,y)-b\le |Q(x)-Q(y)|\le d_\xi(x,y).
\end{equation}
Moreover
\begin{equation}\label{eq:coarserays}
 Q(r_{x,\xi}(t))=Q(x)+te_1.
\end{equation}
Indeed, choose $y\in P(c)$ with $q_\xi(y)=q_\xi(x)$. The same
equality holds after shifting both points towards $\xi$, and on
$P(c)$ the formula follows from the splitting.

Take the closure of these normalized pairs $(\xi,Q)$ for cone and
locally uniform convergence, writing $\mathcal Q_\xi$ for the fiber.
The family is compact by equicontinuity, projects onto $\bd$,
and is invariant under $(\xi,Q)\mapsto
(g\xi,Q\circ g^{-1}-Q(g^{-1}o))$ for $g\in\Ga$.
All maps are $1$-Lipschitz and satisfy \eqref{eq:coarserays}.
Over every $\xi\in G$, \eqref{eq:coarsequotient} persists by
continuity of $d_\xi$.

For arbitrary $\xi\in\bd$, $Q\in\mathcal Q_\xi$ and a line $d_0$
ending at $\xi$, there is an $r$-flat $F'$ in $P(d_0)$ containing
a line parallel to $d_0$ such that $Q|_{F'}$ is
an isometry onto $\R^r$. Indeed, let $(\xi_i,Q_i)$ be approximating
generic pairs. Passing to a subsequence, arrange that the rays from
$d_0(-i)$ towards $\xi_i$ and $\xi$ stay within $1/i$ on $[0,2i]$.
Choose a line $d_i$ ending at $\xi_i$ with
$d(d_i(-i),d_0(-i))\le D$. Then $d_i$ stays within $D+1/i$ of
$d_0$ on $[-i,i]$. By the lemma, $d_i$ lies in an $r$-flat on which
$Q_i$ is isometric. Indeed the quotient maps $P(d_i)$ isometrically
onto $Y_{\xi_i}$, whose maximal flats project isometrically. Taking a
pointed limit at $d_i(0)$ gives $F'$ as required.

\subsection{The projection on a maximal flat}
Apply \cite[Proposition~10.1]{CLS}, which requires only properness
and cocompactness. Use its notation $f:\R^n\to X$,
$F=f(\R^n)$, $U$, $E$, $a$ and $\xi_v$. For $v\in U\setminus E$
and $Q\in\mathcal Q_{\xi_v}$ apply the preceding construction to
$d_0$ along $f(\R v)$. The distance to $F$ is constant along each
line in $F'$ parallel to $d_0$. By the cited proposition this
constant is less than $a$. Hence the distance to $F$ is bounded
and convex on $F'$, and therefore constant, say $h$.

The projection of $F'$ to $F$ is an isometry onto its image.
Indeed, for $p\in F'$ and $z=\pi_F(p)$, the constant distance
implies $\pi_{F'}(z)=p$. Both projections are $1$-Lipschitz.
Thus $\pi_F(F')=f(W)$ for an affine $r$-plane $W\subset\R^n$.
For $p\in F'$ and $z=\pi_F(p)$ one has
$d(z,p')^2=h^2+d(p,p')^2$ for all $p'\in F'$, by the flat
rectangle lemma applied to the two mutually projecting segments.
Consequently
\[
 |Q(z)-Q(p')|^2\le h^2+|Q(p)-Q(p')|^2 .
\]
Since $Q(F')=\R^r$, this forces $Q(z)=Q(p)$.
Thus $Qf$ is isometric on $W$. Comparing distances to all points
of $W$ now gives, as in \cite[Section~11.1]{CLS},
\[
 Qf(z)=Qf(0)+Az,\qquad AA^*=\mathrm{id}_{\R^r}.
\]
The finite net and closed cover argument of that section applies
unchanged. It yields a fixed ball $\Omega=B_R(v_0)\subset U$ and
a fixed $A_0$ such that for every $v\in\Omega$ some $Q,A$ as above
satisfy $\|A-A_0\|\le1/8$.

\subsection{Collapse and lifting}
We adapt \cite[Lemma~9.1]{CLS} to collapse a full sphere to any
prescribed point in the cone topology. Choose $\Sigma$, $K$ and $J$
as in \cite[Lemma~3.3]{CLS}. Minimality of the action on $\bd$ gives
$Jx=K$ for each $x\in K$ by \cite[(3.2)]{CLS}.

Suppose $K$ contains antipodes $p,q$. Since the pair is
incompressible, Lemma~\ref{lem:inc} gives $|p,\hat q|=0$ for every
$\hat q\in\Ant(q)$. Thus $\gamma p$ is the unique antipode of
$\gamma q$ for every $\gamma\in\Ga$. By \eqref{eq:anti} this antipode
lies in $\Sigma$. Hence $\Ga p\subset\Sigma$, and minimality implies
$\bd=\Sigma$. In this case $\Ga$ preserves the parallel set of the
chosen flat and the flat over the circumcenter of its bounded cross
section. Its action on this flat is crystallographic, contradicting
minimality on the sphere for $n\ge2$.

Thus $K$ contains no antipodal pair. The fixed point argument
following \cite[Lemma~3.3]{CLS} and transitivity of $J$ imply that
$K$ is a singleton. Applying \cite[Lemma~3.4]{CLS} to $M=\bd$ gives
the required collapse.

Fix $\eta\in G$ and an $r$-flat $F_*$ in the parallel set of a line
ending at $\eta$, with coordinates chosen so that $e_1$ points
towards $\eta$. We may take the origin to be the normalization
point $o$, by renormalizing the family. For $L>0$ put
$z_0=o$, $z_j=Le_j$ for $1\le j\le r$. Using continuity at $\eta$
of the finitely many $d_\xi(z_i,z_j)$ and of the Busemann functions,
choose a cone neighborhood of $\eta$ where
\[
 |b_{\xi,o}(z_2)|<1,\qquad
 d_\xi(z_i,z_j)>d(z_i,z_j)-1\quad(0\le i,j\le r).
\]
The second estimate is used first for generic pairs. By approximation
within this open neighborhood and \eqref{eq:coarsequotient}, every
map over the neighborhood satisfies
\[
 d(z_i,z_j)-1-b\le |Q(z_i)-Q(z_j)|\le d(z_i,z_j).
\]
Collapse $\partial_T F$ into this neighborhood by $g\in\Ga$ and put
$x_j=g^{-1}z_j$. By equivariance, uniformly in $v\in\Omega$ and
$Q\in\mathcal Q_{\xi_v}$,
\[
 |b_{g\xi_v,o}(z_2)|<1,\qquad
 |Q(x_j)-Q(x_0)-LBe_j|\le L\eps_L\quad(1\le j\le r)
\]
for some orthogonal $B$ depending on the pair, where $\eps_L\to0$.
Indeed, the Gram matrix of the normalized differences tends uniformly
to the identity by polarization, so the assertion follows by polar
decomposition. Thus the error in the second estimate of
\cite[(11.2)]{CLS} is now $o(L)$.

The proof of the local inverse estimate in \cite[Lemma~11.1]{CLS}
now applies with one change. In the notation there,
$m_j=(p_j-p_0)/L$ with $p_j\in C_{x_j}[v]$,
formula \eqref{eq:coarserays} gives
\[
 |m_j|\le 1+4a/L,\qquad
 |Am_j-Be_j|\le 4a/L+\eps_L.
\]
Consequently $|m_j-A^*Be_j|^2\le16a/L+16a^2/L^2+2\eps_L$,
still less than $1/(64r)$ for all sufficiently large $L$.
All remaining arguments use only this bound and
$\mathcal H^{n-1}(E)=0$. Explicitly, the map
\[
 v\longmapsto
 \left(\left(-\frac{|v|}{L}b_{g\xi_v,o}(z_j)\right)_{j=1}^r,
                 \operatorname{pr}_{\ker A_0}v\right)
\]
has local $2$-Lipschitz inverses off $E$. A line in the second
coordinate direction through the image of a point in $B_{R/2}(v_0)$
can be chosen to avoid the image of $E\cap\Omega$ by orthogonal
projection. The local inverses lift a segment of length $R/8$ on
this line, since the lift stays in $\overline B_{3R/4}(v_0)$ and
any limiting point is outside $E$. Yet the absolute value of the
second coordinate is less than $2/L$. This is impossible for
$4/L<R/8$ and proves Proposition~\ref{prop:coarseminimal}.

\section{Closed symmetric sets at infinity}\label{sec:sym}

Here we give the argument for the other branch of the proof.
We use the method of \cite{StaII,Ideal}. We detail the passage to
the spherical submetry and give an alternative reflection argument
to avoid using the links of points of $X$.

\begin{proposition}\label{prop:ideal}
Suppose $n\ge2$ and $Z$ contains a nonempty proper cone-closed
subset containing every antipode of each of its points.
Then $Z$ is a spherical join or a spherical building.
\end{proposition}

\subsection{The quotient}
We call a set \emph{symmetric} if it contains every antipode of
each of its points. In \cite[Section~1.3]{CLS} the corresponding
condition is imposed only on pairs of endpoints of lines.
For a nonempty closed symmetric set $A$ put
$f_A(z)=\inf_{a\in A}|z,a|$ and $F_A(z)=\sup_{a\in A}|z,a|$.
Both functions are lower semicontinuous, using compactness of $A$
for the first. We claim
\begin{equation}\label{eq:profile}
 f_A+F_A=\pi .
\end{equation}
The inequality $\ge\pi$ follows from the triangle inequality and
symmetry. On any full sphere $\sigma$, formula \eqref{eq:anti}
shows that for $z\in\sigma$ and $a\in A$ there is $b\in A\cap\sigma$
with $|z,b|=\pi-|z,a|$. Thus the reverse inequality holds there,
and lower semicontinuity and cone density give it everywhere. In
particular $f_A$ is continuous, $f_A\le\pi/2$, and $f_A$ takes the
same value at antipodes. For the last assertion use
$\pi\le f_A(z)+F_A(z^*)$ for $z^*\in\Ant(z)$ and interchange the two
points.

For $z\in Z$ intersect all closed symmetric sets containing $z$ to
obtain $B_z$. Every $f_A$ is constant on $B_z$ since its levels are
closed and symmetric. Taking $A=B_y$ for $y\in B_z$ shows that
$B_y=B_z$. Thus these sets partition $Z$ into equidistant fibers.
The projection $\delta:Z\to\Delta$ with the distance between fibers
is a submetry, since the distances are attained. Its restriction to
every full sphere is also a submetry onto $\Delta$. Indeed for
$z\in\sigma$ choose $a\in A$ nearest to $z$ and the point $b$ above.
Then $-b\in A\cap\sigma$ is nearest as well. This also shows that
$\Delta$ is compact and geodesic. The map $\delta$ is cone continuous
by the continuity of the distance functions to fibers. The quotient is
nontrivial by hypothesis, and isometries of $X$ act on it by isometries.

Call a segment horizontal if $\delta$ maps it isometrically to a
segment. We use \emph{piecewise horizontal} for a finite
concatenation of such segments. If $p,q$ are in different fibers
and $|p,q|=d_\Delta(\delta p,\delta q)$, then
\eqref{eq:profile} for $B_p$ shows that $|q,p^*|=\pi-|p,q|$ for
every $p^*\in\Ant(p)$. Hence $pq$ extends to every such $p^*$,
and likewise with the endpoints interchanged. Every antipodal pair
can be joined by a meridian of length $\pi$ by first choosing a
horizontal segment to some other fiber. Thus the Tits diameter is $\pi$.

\subsection{Horizontal segments and spherical triangles}
Every horizontal pair is incompressible by equivariance and cone
continuity of $\delta$. Any horizontal segment $c$ of length $<\pi$
and any $z\in Z$ span a possibly degenerate spherical triangle,
allowing a great circle when the perimeter is $2\pi$.
Indeed, pulling from $z$ gives a limit operator $T$ which is isometric
on $c\cup\{z\}$ and maps $c$ into a spherical suspension with pole
$Tz$ by \cite[(2.9)]{CLS}, so the claim follows by rigidity of
$\mathrm{CAT}(1)$ comparison.

In particular, horizontal segments do not branch in their interiors,
and a horizontal germ is the unique geodesic germ with its initial
direction.

\subsection{Horizontal directions and antipodes}
Write $H_p$ for the horizontal directions at $p$. A direction is
genuine if represented by a nonconstant segment. We prove that
$H_p$ is \emph{almost symmetric} in the sense of \cite[Section~4.2]{StaII},
that is,
\[
 \text{every genuine opposite of a direction in $H_p$ belongs to $H_p$.}
 \tag{$*$}
\]
We adapt the proof of \cite[Proposition~4.12]{StaII}, replacing the map through
a link of $X$ by the retraction $\rho:Z\to\Sigma$ of
\cite[Lemma~3.1]{CLS}. Since $\rho$ is a limit operator fixing
$\Sigma$ and $\delta(\Sigma)=\Delta$, equivariance and cone
continuity give $\delta\rho=\delta$.

Let $A_p$ consist of the points reachable from $p$ by finite antipodal
chains whose vertices after the first lie on full spheres.
Then $A_p\cap\Sigma$ is dense in $B_p\cap\Sigma$. Indeed, if
$p_i\in A_p$ converge to $q$ and $z\in\Ant(q)$, choose $z_i\to z$
with $z_i$ on full spheres $\sigma_i$. By \eqref{eq:anti} we can choose
\[
 a_i\in\Ant(p_i)\cap\sigma_i\subset A_p,\qquad
 |a_i,z_i|=\pi-|p_i,z_i|\longrightarrow0 .
\]
Thus the cone closure of $A_p$ is symmetric, hence equals $B_p$. For $z\in B_p\cap\Sigma$ take
$q=-z$, $z_i=z$ and $\sigma_i=\Sigma$ to obtain the asserted density.

Choose $x\in A_p\cap\Sigma$ in the relatively open dense $C^{1,1}$
part of $B_p\cap\Sigma$ \cite[Proposition~6.1 and Theorem~6.5]{KL}.
There the restricted horizontal directions form the unit normal
sphere, so the proof of \cite[Lemma~4.8]{StaII} with $f=\rho$ gives
$(*)$ at $x$. The arguments of \cite[Lemmas~4.9--4.10 and Corollary~4.11]{StaII}
propagate $(*)$ back to $p$. Indeed, horizontal segments extend to
every prescribed antipode by Section~5.1, and at each vertex after
the first every incoming direction has a genuine opposite in a full
sphere through that vertex by \eqref{eq:anti}.

Every horizontal germ has a genuine opposite by extending the reversed
segment using Section~5.1. This opposite is horizontal by $(*)$.
Thus, as in \cite[Lemma~4.10]{StaII}, the meridians between any
antipodes $p,p^*$ induce an isometry $H_p\to H_{p^*}$.

On every full sphere $\sigma$, $(*)$ makes the normal cones of the
restricted fibers linear. Thus the fibers are $C^{1,1}$ submanifolds
and $\delta|_\sigma$ is transnormal
\cite[Proposition~6.1 and Theorem~1.9]{KL}. Write $H_p^\sigma$
for the normal space in $T_p\sigma$.

Finally, extend a horizontal germ at $p$ to $-\rho(p)$, an antipode
of $p$ since $\rho$ is $1$-Lipschitz. Its image under $\rho$ is a
great semicircle initially normal to a fiber, hence piecewise
horizontal. Since $\delta\rho=\delta$, so is the original meridian.
All continuations up to length $\pi$ have the same projection to
$\Delta$ by comparison with a meridian in an opposite horizontal
direction, as in \cite[proof of Lemma~4.13]{StaII}.

\subsection{Reflections on a full sphere}
Fix a full sphere $\sigma=S(\R^n)$. A reflecting wall is a great
hypersphere whose reflection preserves $\delta|_\sigma$. The proof of
\cite[Proposition~4.5]{Ideal} applies without change and shows that
\begin{equation}\label{eq:wall}
 \text{every point of $\sigma$ which is a Tits limit of points outside
 $\sigma$ lies on a reflecting wall.}
\end{equation}

\begin{proposition}\label{prop:reflections}
Let $P:S(E)\to Y$ be a transnormal submetry of the unit sphere of a
Euclidean space $E$. Write $H_x^P\subseteq x^\perp$ for the normal space
to the fiber at $x$. Let $W$ be generated by all reflections $r_a$
in $a^\perp$ with $P\circ r_a=P$, and let $L$ be the span of their
unit normals $a$. Then exactly one of the following holds.
\begin{enumerate}
\item There is a subspace $U\subseteq E$ of dimension at least two such
that $P$ is invariant under $\mathrm O(U)$ acting trivially on $U^\perp$
and $H_u^P=U^\perp$ for every $u\in S(U)$.
\item The group $W$ is finite and $\pr_L$ is constant on each connected
component of every fiber. In particular, if $L=E$, all fibers are finite.
\end{enumerate}
\end{proposition}
\begin{proof}
Suppose first that $H_a^P\ne a^\perp$ for some reflecting normal $a$.
Put $V=H_a^P$ and $U=V^\perp$. Then $a\in U$ and $\dim U\ge2$.
For $x\notin a^\perp$ and a unit vector $v\in H_x^P$, the great circle
with initial data $(x,v)$ meets the wall transversally at some $y$.
By transnormality and $r_a$-invariance, its tangent at $y$ and the
reflected tangent both lie in $H_y^P$. Their difference is a nonzero
multiple of $a$.
Hence the great circle from $y$ to $a$ is normal to the fibers, so
$y\in H_a^P=V$. Since $y\in\spanlin\{x,v\}$ and $\pr_U x\ne0$,
$\pr_U v$ is parallel to $\pr_U x$.

Thus for any skew endomorphism $A$ of $U$, extended by zero on $V$,
the field $x\mapsto Ax$ is tangent to the fibers off the wall.
By uniqueness of integral curves on each $C^{1,1}$ fiber,
$P(\exp(tA)x)$ is locally constant whenever $\exp(tA)x$ is off the
wall. For $x\notin a^\perp$ the orbit meets the wall only at isolated
times by analyticity. Continuity gives $\mathrm{SO}(U)$-invariance
everywhere, and $r_a$ gives $\mathrm O(U)$-invariance. Thus
$H_u^P=V$ for all $u\in S(U)$. In this case $W$ contains all
reflections with normals in $U$, so it is infinite.

Otherwise $H_a^P=a^\perp$ for every reflecting normal $a$. Every
great circle through $a$ is then normal to the fibers. Hence
$\pr_{x^\perp}a\in H_x^P$ for every $x$, so $\langle x,a\rangle$
is constant on each connected component of a fiber. The same holds
for $\pr_L$. If $L=E$, the fibers are therefore discrete and compact.

Choose a basis of $L$ among the reflecting normals. Each basis vector
is isolated in its fiber, so its $W$-orbit is uniformly discrete and
hence finite. Since $W$ fixes $L^\perp$ pointwise, each element of $W$
is determined by the images of these basis vectors. Thus $W$ is finite.
\end{proof}

\subsection{The rotation case}
Suppose the first alternative of Proposition~\ref{prop:reflections}
holds for $\delta|_\sigma$. Put $V=U^\perp$, which is nonzero since
$\Delta$ is nontrivial. Since $H_u^\sigma=V$ for every $u\in S(U)$,
every quarter circle from $S(U)$ to $S(V)$ is piecewise horizontal
by transnormality.

Fix $w\in S(V)$ and a great circle $C\subset S(U)$. By rotation
invariance, the meridians in $\sigma$ from $w$ to $-w$ through $C$
admit a common finite subdivision into horizontal segments.
By Sections~5.2--5.3, branching on a piecewise horizontal round
circle transfers to the antipodal point with reversed orientation.
As in \cite[proof of Corollary~5.3]{Ideal}, the argument in
\cite[proof of Lemma~4.20]{StaII} now shows that the only possible
interior branch point of each meridian is its midpoint.
Thus no open quarter circle from $S(U)$ to $S(V)$ branches in $Z$.

The proof of \cite[Proposition~4.18]{StaII} applies to the join
$\sigma=S(U)\circ S(V)$ since every point of $Z$ has an antipode
in $\sigma$ by \eqref{eq:anti}. We obtain
\begin{equation}\label{eq:polar}
 P:=\{p\in Z: |p,w|=\pi/2\ \text{for all }w\in S(V)\}
   =\Ant(S(U)).
\end{equation}
The same argument shows that $P$ is closed, $\pi$-convex and symmetric.
Since $P$ contains $S(U)$ and misses $S(V)$, the splitting theorem
\cite[Theorem~2.9]{BMS} gives a nontrivial join.

\subsection{The remaining walls}
Suppose now that $Z$ is irreducible. By Section~5.5 only the second
alternative of Proposition~\ref{prop:reflections} can hold for
$\delta|_\sigma$. Thus there are finitely many reflecting walls.
Let $L$ be the span of their normals.

We claim that $L=\R^n$, cf.~\cite[proof of Lemma~5.5]{Ideal}.
Otherwise choose $e\in S(L^\perp)$. Since $\delta|_\sigma$ is
nontrivial, $H_e^\sigma\ne\{0\}$. By Proposition~\ref{prop:reflections}
it contains $L$ and hence admits a unit vector outside all reflecting
walls. The corresponding semicircle has regular interior by
\eqref{eq:wall}. Thus $-e$ is the only antipode of $e$ by Section~5.1,
contradicting \cite[Proposition~2.15]{CM}.

By Proposition~\ref{prop:reflections}, every point of $Z$ has only
finitely many antipodes in $\sigma$. Thus the proof of
\cite[Proposition~5.8]{Ideal}, using \cite[Lemmas~2.10--2.11]{CM},
yields geodesic completeness of $Z$. Proposition~\ref{prop:ideal}
now follows from \cite[Main Theorem]{Lyt}.

\section{Combining the alternatives}\label{sec:conclusion}
\begin{proof}[Proof of Theorem~\ref{thm:boundary}]
Suppose that $\Ga$ has no rank-one axis. By Section~\ref{sec:reduction}
we may assume that $Z$ is connected, has dimension at least one and
does not split as a nontrivial spherical join.
Section~\ref{sec:pair} gives antipodal minimal points
with orbit closures $M,N$. Every ideal point has a dual by
cocompactness. Thus \cite[Lemma~2.4]{CLS} gives $\Ant(M)\subset N$
and $\Ant(N)\subset M$.

Suppose $M\cup N=\bd$. Since distinct minimal sets are disjoint
and $\bd$ is connected, $M=N=\bd$. Proposition~\ref{prop:coarseminimal}
then gives a rank-one line. Its endpoints are $\Ga$-dual by
\cite[Lemma~2.4]{CLS}. Ballmann's closing lemma in the form
stated in \cite[Lemma~3.7]{Link} yields a $\Ga$-periodic rank-one line,
a contradiction.

Thus $M\cup N$ is a nonempty proper closed symmetric set.
Proposition~\ref{prop:ideal} shows that $Z$ is a spherical building.
Since $Z$ is irreducible and a round sphere of positive dimension
is a nontrivial join, $Z$ carries a thick irreducible building
structure.

Finally, in either alternative the endpoints of every line are
joined by a Tits semicircle. By \cite[Lemma~2.8]{CM} every line
therefore bounds a flat half-plane. This proves the last assertion.
\end{proof}

\section{The model in rank at least three}\label{sec:model}

\begin{proof}[Proof of Corollary~\ref{cor:model}]
Apply Theorem~\ref{thm:boundary}. If $\Tits$ splits as a nontrivial
join, let $X_0\subset X$ be a minimal nonempty closed convex
$\Ga$-invariant subset as in Section~\ref{sec:reduction}. Then
$\partial_T X_0=\Tits$ and the full isometry group of $X_0$ acts
minimally and cocompactly. By \cite[Proposition~2.13]{CM} the
given join is induced by a product decomposition of $X_0$.
Both factors are unbounded since their boundaries are nonempty.

Suppose now that $B=\Tits$ is a thick irreducible spherical building.
By \cite[Proposition~2.17 and its proof]{CM}, the homomorphism
$\Ga\to\operatorname{Homeo}(\bd)$ is proper. In particular, $B$ has
infinitely many chambers.

By \cite[Proposition~3.5]{CM}, the cone topology makes $B$ a compact
spherical building.

Since $n\ge3$, $B$ is Moufang by Tits' theorem. By
\cite[Theorem~1.2 and Propositions~6.3--6.4]{GKMW} we may identify
$B$ with the boundary of an irreducible symmetric space of noncompact
type or a locally finite Bruhat--Tits building $Y$ of rank $n$.
The identification is a Tits isometry and a homeomorphism for the
cone topologies. By \cite[Addendum~1.3]{Leeb} each $\gamma\in\Ga$
induces a homothety of $Y$. Its scale is one since it preserves
the range of sectional curvatures or the minimum spacing of parallel
walls, respectively. The extension is unique by
\cite[Lemma~2.18]{CM}. Since $\operatorname{Isom}(Y)$ acts continuously
on $\partial_\infty Y$, properness of the boundary homomorphism
implies that $\Ga$ acts properly on $Y$.

Suppose that the action on $Y$ is not cocompact. The Dirichlet
domain centered at $y\in Y$ is then unbounded and star-shaped
about $y$, so it contains a ray $y\xi$. Choose a sequence
$(\gamma_i)$ in $\Ga$ pulling from $\xi$ in $X$. Passing to a
subsequence, we may assume that
\[
 \gamma_i y\to a,\qquad \gamma_i^{-1}y\to b,\qquad
 \gamma_i\xi\to\xi'.
\]
Since $y\xi$ lies in the Dirichlet domain, we have
\[
 b_{\gamma_i\xi,y}(\gamma_i y)=-b_{\xi,y}(\gamma_i^{-1}y)\le0.
\]
By convexity and passage to the limit, $b_{\xi',y}$ is nonpositive
along $ya$. Hence $|\xi',a|\le\pi/2$, as in
\cite[proof of Lemma~2.2]{CLS}.

By \cite[Proposition~3.30]{Tits}, chambers containing $b$ and $\xi$
have a common opposite $C$. Choose $p\in C\cap\Ant(b)$ and
$q\in C\cap\Ant(\xi)$. Since $\diam C<\pi/2$ by
\cite[Section~3.A]{CM}, we have $|\xi,p|\ge\pi-|q,p|>\pi/2$.
By $\pi$-convergence in $Y$ \cite[Lemma~2.3]{CLS}, we have
$\gamma_i p\to a$. The pulling lemma in $X$
\cite[Lemma~2.5, (2.9)]{CLS} now gives
$|\xi',a|=|\xi,p|>\pi/2$, a contradiction.
\end{proof}

\end{document}